\documentclass[11pt,a4paper]{article}
\usepackage[margin=25mm]{geometry}
\usepackage{amsmath,amssymb,amsthm,bm}
\usepackage{microtype}
\usepackage{tikz}
\usetikzlibrary{arrows.meta}
\usepackage[numbers,sort&compress]{natbib}
\usepackage[hidelinks]{hyperref}
\hypersetup{pdftitle={Characterization of phase-type distributions by feedback Cox representations},
 pdfauthor={Oscar Peralta}}
\allowdisplaybreaks[1]
\numberwithin{equation}{section}
\theoremstyle{plain}
\newtheorem{theorem}{Theorem}[section]
\newtheorem{lemma}[theorem]{Lemma}
\newtheorem{corollary}[theorem]{Corollary}
\newtheorem{proposition}[theorem]{Proposition}
\theoremstyle{definition}
\newtheorem{definition}[theorem]{Definition}
\newtheorem{example}[theorem]{Example}
\theoremstyle{remark}
\newtheorem{remark}[theorem]{Remark}
\newcommand{\PP}{\mathbb P}
\newcommand{\one}{\bm 1}
\newcommand{\Erl}{\operatorname{Erlang}}
\newcommand{\diag}{\operatorname{diag}}

\title{Characterization of phase-type distributions\\ by feedback Cox representations}
\author{Oscar Peralta\\[3pt]
\small Department of Mathematical Sciences, University of Copenhagen\\
\small\texttt{opg@math.ku.dk}}
\date{}

\begin{document}
\maketitle

\begin{abstract}
We give a direct constructive proof of O'Cinneide's characterization theorem for phase-type distributions based on a renewal decomposition of the absorption time. Every phase-type distribution admits a feedback Cox representation with arbitrarily small probability of feedback, answering a question of Commault and Mocanu. For distributions with nonreal poles, the minimum number of stages needed to reduce this probability below $\varepsilon$ is of order $\log(1/\varepsilon)$. By path reversal, we characterize the finite families of phase-type distributions admitting a common unicyclic generator and determine which transient generators can be intertwined with a unicyclic one.
\end{abstract}
{\small\noindent\textit{Keywords.}\enspace phase-type distribution; feedback Cox chain; unicyclic generator; positive realization; intertwining\\[2pt]
\par}

\section{Introduction}

Suppose that the service time of a customer in a queue is represented by the time to absorption in a finite continuous-time Markov chain \cite{Ne81}. If the model depends on the chain only through the duration of the service, we are free to replace it by any other chain with the same absorption law. Which service time distributions admit such a representation, and how simple can we make the chain?

Distributions admitting such a representation are called phase-type (PH). O'Cinneide \cite{OC90} answered the first question by showing that a probability law on $(0,\infty)$ is PH if and only if it has a strictly positive continuous density and its Laplace transform is rational with a unique pole of maximal real part. We give a direct constructive proof of this theorem which also addresses the second question. In our construction service begins at the first of a line of exponential stages. Upon completing a stage, the customer either advances one stage, leaves the system or returns to the beginning.

The passage from a probability law to a Markov chain is closely related to the \emph{positive realization problem}. A density with rational Laplace transform admits a matrix-exponential representation \cite{BN17}, meaning that it can be written as
\begin{equation}\label{me}
f(t)=\bm\alpha e^{\bm Tt}\bm t,\qquad t>0,
\end{equation}
for a row vector $\bm\alpha$, a square matrix $\bm T$ whose eigenvalues have negative real parts, and a column vector $\bm t$; its Laplace transform is then the rational function
\[
L(s)=\bm\alpha(s\bm I-\bm T)^{-1}\bm t .
\]
Even when the density is strictly positive, the entries of $\bm\alpha$ and $\bm t$ in a given representation may have either sign. In positive realization theory one asks whether the same $L$ can be represented, possibly in higher dimension, with $\bm\alpha$ and $\bm t$ nonnegative and all off-diagonal entries of $\bm T$ nonnegative. A PH representation gives a positive realization $(\bm\alpha,\bm T,-\bm T\one)$ in which $\bm\alpha$ is a probability row, $\bm T$ is a transient generator and $\one$ is the column of ones. Here we also prescribe which entries of $\bm T$ may be nonzero.

Anderson, Deistler, Farina and Benvenuti \cite{ADFB96} study the existence of nonnegative realizations in discrete time. Benvenuti and Farina \cite{BF04} survey the positive realization problem, and Kim \cite{Kim15} discusses its relation to PH distributions. In the PH setting, O'Cinneide's work \cite{OC90,OC91} relates the existence of a Markovian representation to the geometry of invariant polytopes. Maier \cite{Ma91} derived the continuous-time characterization from its discrete-time counterpart.

In their constructive proof, Horv\'ath and Telek \cite{HT15} use the monocyclic representations of Mocanu and Commault \cite{MC99}. They introduce a separate feedback-Erlang block for each conjugate pair of nonreal poles, counting multiplicities. A feedback jump takes the chain back to the first stage of its own block, so the cycles are disjoint.

In our construction every cycle passes through the first stage of service. A feedback jump therefore restarts the entire service, and this renewal is the basis of our proof. Consider the first attempt at absorption, which ends when the chain is absorbed or returns to its starting point. In the former case the duration of the attempt is the entire service time, while in the latter case the remaining service time has the original distribution and is independent of the duration of the first attempt. If $f_{\mathrm{a}}$ and $f_{\mathrm{r}}$ are the respective contributions of these two events to the density of the duration of the attempt, the service time density $f$ satisfies
\[
f=f_{\mathrm{a}}+f_{\mathrm{r}}*f .
\]
We use this equation to construct the chain from $f$, choosing the probabilities of return so that the Laplace transform of $f_{\mathrm{a}}=f-f_{\mathrm{r}}*f$ has only real poles. The difficulty is to ensure that the resulting $f_{\mathrm{a}}$ can be realized on the very same line of exponential stages as $f_{\mathrm{r}}$. We achieve this by allowing returns only after a large number of stages, with a probability $q$ that can be made arbitrarily small. For a fixed law with nonreal poles, the least number of stages needed to make the probability of feedback smaller than $\varepsilon$ is of order $\log(1/\varepsilon)$ as $\varepsilon\downarrow0$ (Proposition~\ref{pr:size}).

The resulting chain is known as a \emph{feedback Cox chain}. Cox \cite{Cox55} used stages with possibly complex parameters to represent rational transforms. With genuine rates and probabilities, a line without returns suffices precisely for the PH laws whose poles are all real \cite{Cu82,OC91}. Commault and Mocanu \cite[Problem~2 and Figure~11, p.~574]{CM03} asked which PH laws can be represented if returns to the first stage are allowed. Theorem~\ref{th:main} shows that this single modification suffices for the entire class.

Since the number of failed attempts before absorption is geometric, the construction also gives a representation of every PH law involving a single geometric sum. Reading the attempts backwards yields a unicyclic representation, answering a question of He and Zhang \cite{HZ05}. Once the holding rates are fixed, the probabilities of ending an attempt by a return from each stage determine the reversed generator, while those of ending it by absorption determine the initial distribution.

This separation leads to a problem of simultaneous positive realization. By taking the block diagonal sum of their generators, we can represent any finite family of PH laws with the same generator and exit column, varying only the initial row. When can we do so if we require the common generator to be unicyclic? Theorem~\ref{th:common} shows that a finite family admits a common unicyclic generator exactly when every nonreal pole of any member lies strictly to the left of the rightmost pole of every member. Applying this criterion to the absorption laws from the individual states of a chain with transient generator $\bm T$, we determine when there exist a unicyclic generator $\bm U$ and a row-stochastic matrix $\bm P$ satisfying $\bm T\bm P=\bm P\bm U$ (Theorem~\ref{th:inter}). Such a matrix links the two chains at all times and preserves the law of the absorption time. Such an intertwining always exists when $\bm T$ is irreducible. For reducible generators, existence may fail, and when an intertwining does exist, the lower bound in Proposition~\ref{pr:order} shows that the least possible order of $\bm U$ can be arbitrarily large even for a four-state generator $\bm T$.

\section{Feedback Cox chains and the characterization theorem}\label{sec:char}

Throughout we consider laws on $(0,\infty)$, since an atom at zero can be included by allowing immediate absorption.

Consider a finite continuous-time Markov chain with one absorbing state and $n$ transient states. Write $\bm\alpha$ for its initial probability row on the transient states, $\bm T$ for the transient generator and $\bm t=-\bm T\one$ for the column of absorption rates. Thus $\bm T$ is a Metzler matrix, meaning that its off-diagonal entries are nonnegative, and its row sums are nonpositive. The law of the time to absorption is called \emph{phase-type} and the order of the representation $(\bm\alpha,\bm T)$ is $n$. Its density has the matrix-exponential form \eqref{me} with $\bm t=-\bm T\one$, and its Laplace transform is given by
\begin{equation}\label{ph}
f(t)=\bm\alpha e^{\bm Tt}\bm t,\qquad
L(s)=\bm\alpha(s\bm I-\bm T)^{-1}\bm t.
\end{equation}
We refer to the poles of $L$ as the poles of the law. Each is an eigenvalue of $\bm T$, although some eigenvalues may disappear from the transform through cancellation. When a single pole has maximal real part, we call it the \emph{rightmost pole}. Its multiplicity need not be one.

In an ordinary Cox chain the process visits successive stages until absorption, so the stage at which absorption takes place determines the entire route. We now allow the process to return to the beginning of the line before absorption.

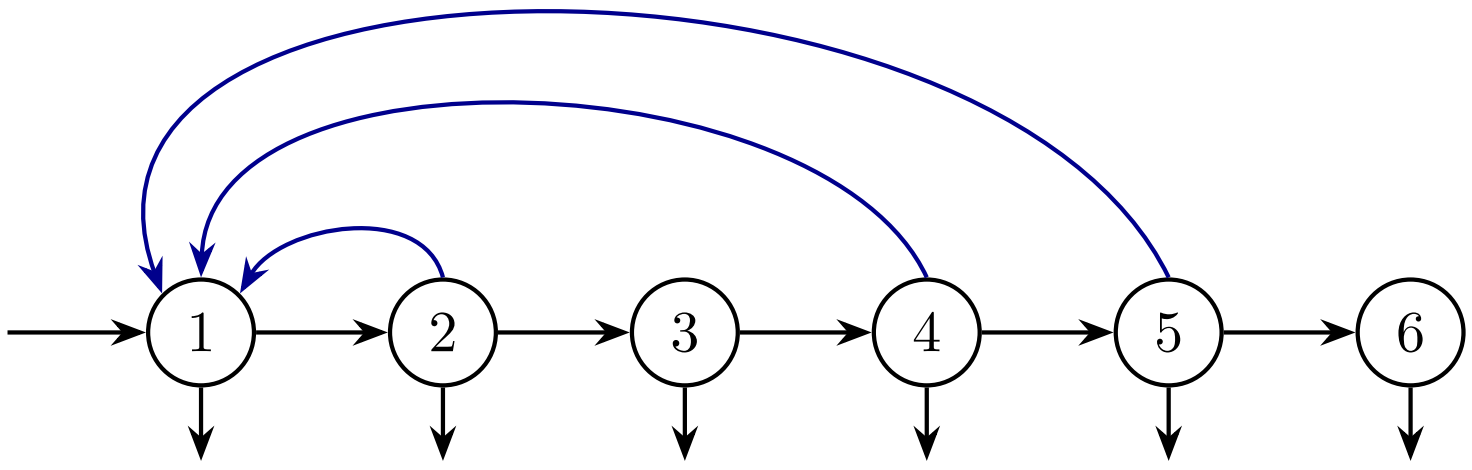
\begin{figure}[htbp]
\centering
\begin{tikzpicture}[x=1.6cm,y=0.85cm,>=Stealth,thick,
 phase/.style={draw,circle,minimum size=7mm,inner sep=0pt},
 back/.style={->,blue!55!black}]
\foreach \i in {1,...,6} \node[phase] (a\i) at (\i,0) {\i};
\foreach \i/\j in {1/2,2/3,3/4,4/5,5/6} \draw[->] (a\i)--(a\j);
\draw[back] (a2.north) to[out=105,in=60] (a1.north east);
\draw[back] (a4.north) to[out=115,in=88,looseness=0.85] (a1.north);
\draw[back] (a5.north) to[out=116,in=110,looseness=1] (a1.north west);
\draw[->] (0.2,0)--(a1.west);
\foreach \i in {1,...,6} \draw[->] (a\i.south)--(\i,-1.0);
\end{tikzpicture}
\caption{A feedback Cox chain. A return from stage 2, 4 or 5 starts a new attempt. The downward arrows lead to the same absorbing state.}\label{fig:chain}
\end{figure}

\begin{definition}
A \emph{feedback Cox chain} is a finite continuous-time Markov chain that starts at stage~1 of a line of transient states $1,\ldots,n$ as in Figure~\ref{fig:chain}. The rates of the forward jumps $i\to i+1$ for $i<n$ and of absorption from $n$ are positive. The only other transitions allowed are absorption from $i<n$ and returns $i\to1$ from $i\ge2$.
\end{definition}

In matrix terms the initial row and transient generator have the form
\[
\bm\alpha=\bm e_1^\top,\qquad \bm T=\bm D+\bm c\bm e_1^\top ,
\]
where $\bm e_1$ is the first coordinate vector, $\bm D$ is upper bidiagonal, $\bm c\ge0$ and $c_1=0$. The entries of $\bm c$ give the rates of return to stage~1. With $n$ stages the graph allows $3n-2$ transition and absorption rates, compared with $n^2$ for an unrestricted graph, although the two representations of a given law may have different orders.

Every cycle in a feedback Cox chain passes through the first stage. The following result shows that we can impose this structure on a representation of any PH law, even if we also prescribe an arbitrarily small upper bound on the probability of traversing a cycle.

\begin{theorem}\label{th:main}
For a probability law on $(0,\infty)$ with Laplace transform $L$, the following are equivalent.
\begin{enumerate}
\item[\textup{(i)}] The law is phase-type.
\item[\textup{(ii)}] The law has a continuous density $f$ strictly positive on $(0,\infty)$, and $L$ is rational with a unique pole of maximal real part.
\item[\textup{(iii)}] The law is that of the absorption time of a feedback Cox chain.
\end{enumerate}
For every law satisfying these conditions and every $\varepsilon>0$, the chain in \textup{(iii)} can be chosen so that the probability $q$ of ever returning to stage~1 satisfies $q<\varepsilon$ and the holding rates are equal up to and including the last stage from which a return is possible.
\end{theorem}

The equivalence of \textup{(i)} and \textup{(ii)} is O'Cinneide's characterization theorem \cite{OC90}. Necessity follows from Lemma~\ref{lem:bound}. We prove sufficiency by constructing the chain in \textup{(iii)} directly from a density satisfying \textup{(ii)}. When there are nonreal poles, Proposition~\ref{pr:size} shows that the minimum number of stages needed to achieve $q<\varepsilon$ is of order $\log(1/\varepsilon)$ as $\varepsilon\downarrow0$. When all poles are real, the construction allows us to dispense with returns altogether, as we shall see in Corollary~\ref{cor:acyclic}.

\section{A renewal construction of feedback Cox chains}\label{sec:proof}

We now prove Theorem~\ref{th:main}, first verifying \textup{(i)}$\Rightarrow$\textup{(ii)} and then proving \textup{(ii)}$\Rightarrow$\textup{(iii)} via a renewal decomposition of the absorption time.

The \emph{spectral bound} of a square matrix is the largest real part of its eigenvalues.

\begin{lemma}\label{lem:bound}
Let $(\bm\alpha,\bm T)$ represent a PH law with density $f$ and Laplace transform $L$, and suppose that every transient state is reachable from the initial distribution. Then $f(t)>0$ for every $t>0$, and the spectral bound of $\bm T$ is the unique pole of $L$ of maximal real part.
\end{lemma}
\begin{proof}
See Appendix~\ref{app:proofs}.
\end{proof}

Any PH law has a representation of this kind, since unreachable states can be deleted \cite[Chapter~2]{Ne81}. As $f$ is continuous and $L$ is rational by \eqref{ph}, Lemma~\ref{lem:bound} establishes \textup{(i)}$\Rightarrow$\textup{(ii)} in Theorem~\ref{th:main}.

\subsection{The renewal equation}\label{sec:attempt}

To prove \textup{(ii)}$\Rightarrow$\textup{(iii)} in Theorem~\ref{th:main}, we first consider an arbitrary feedback Cox chain with absorption density $f$ and examine how its rates determine the duration and outcome of a single attempt. An \emph{attempt} begins on entering stage~1 and ends at absorption or on returning to that stage. Let $f_{\mathrm{a}}$ and $f_{\mathrm{r}}$ be the subdensities of the duration of an attempt on the events of absorption and return, respectively, so that their integrals are $1-q$ and $q$. We have $q<1$ since the chain can reach the last stage and be absorbed there without returning. On a return, the strong Markov property gives a fresh start, so that
\begin{equation}\label{renew}
f=f_{\mathrm{a}}+f_{\mathrm{r}}*f .
\end{equation}
Here $*$ denotes convolution. In particular, $q$ is both the probability of failure at each attempt and the probability that the chain ever returns to its initial stage.

Write $b_1,\ldots,b_n$ for the holding rates and $e_b(t)=be^{-bt}$. Given that an attempt ends at stage $i$, the density of its duration is $h_i=e_{b_1}*\cdots*e_{b_i}$, whether it ends by absorption or return. If $y_i$ and $z_i$ are the unconditional probabilities that an attempt ends at stage $i$ by absorption and return, respectively, then
\begin{equation}\label{mass}
f_{\mathrm{a}}=\sum_{i=1}^n y_i h_i,\qquad f_{\mathrm{r}}=\sum_{i=2}^n z_i h_i ,
\end{equation}
so that $\sum_{i=1}^n y_i=1-q$ and $q=\sum_{i=2}^n z_i$. When the first $i$ holding rates are all equal to $b$, this duration has the Erlang law $\Erl(i,b)$, the law of the sum of $i$ independent exponential times of rate $b$.

Conversely, suppose that the masses in \eqref{mass} are nonnegative, sum together to one and satisfy $y_n>0$. Put $z_1=0$. Given that the attempt reaches stage $i$, choose the probabilities of absorption and return to be
\[
\frac{y_i}{\sigma_i}\quad\text{and}\quad\frac{z_i}{\sigma_i},
\qquad \sigma_i=\sum_{j=i}^n(y_j+z_j).
\]
For $i<n$ the probability of advancing to the next stage is $\sigma_{i+1}/\sigma_i>0$. Since $\sigma_1=1$, the attempt reaches $i$ with probability $\sigma_i$ and hence ends at each stage with the prescribed masses.

We can now start with $f$ and look for a choice of $f_{\mathrm{r}}$ for which both $f_{\mathrm{r}}$ and $f_{\mathrm{a}}=f-f_{\mathrm{r}}*f$ have the form \eqref{mass} on the same line. Here and below hats denote Laplace transforms, which we identify with their rational continuations whenever these exist. Since $\widehat h_i(s)=\prod_{j=1}^i b_j/(s+b_j)$ has only real poles, any $f_{\mathrm{a}}$ of the form \eqref{mass} has a transform with only real poles; the identity $\widehat f_{\mathrm{a}}=(1-\widehat f_{\mathrm{r}})L$ therefore forces $1-\widehat f_{\mathrm{r}}$ to vanish at every nonreal pole of $L$ (counting multiplicities). As the following example illustrates, this suggests how to choose $f_{\mathrm{r}}$.

\begin{example}\label{ex:cos}
Consider the density
\[
f(t)=\frac{10}{7}\big(e^{-t}-e^{-3t}\cos t\big),\qquad t>0 ,
\]
which vanishes at zero, is positive on $(0,\infty)$, and has Laplace transform
\[
L(s)=\frac{10}{7}\left(\frac1{s+1}-\frac{s+3}{(s+3)^2+1}\right),
\]
with a real pole at $-1$ and a conjugate pair of nonreal poles at $-3\pm\mathrm i$. To build a feedback Cox chain for $f$, we seek $f_{\mathrm{r}}$ of the form \eqref{mass} cancelling the nonreal poles in $\widehat f_{\mathrm{a}}=(1-\widehat f_{\mathrm{r}})L$ while leaving nonnegative absorption masses on the same line of stages.

Eliminating the nonreal poles requires $\widehat f_{\mathrm{r}}(-3\pm\mathrm i)=1$. Begin with stages of rate three and put $\zeta(s)=3/(s+3)$, so that $\zeta(s)^i$ is the transform of $\Erl(i,3)$. At $s=-3\pm\mathrm i$ we have $\zeta(s)=\mp 3\mathrm i$; the smallest positive power of $\zeta(s)$ that is positive at both poles is $\zeta(s)^4=81$. Taking four initial stages of rate three and a single return mass $z_4=1/81$ gives $\widehat f_{\mathrm{r}}(s)=\zeta(s)^4/81$, cancelling both nonreal poles. Indeed, since $(s+3)/((s+3)^2+1)=3\zeta(s)/(9+\zeta(s)^2)$ and $1-\zeta(s)^4/81=(9-\zeta(s)^2)(9+\zeta(s)^2)/81$, we obtain
\[
\left(1-\frac{\zeta(s)^4}{81}\right)\frac{s+3}{(s+3)^2+1}=\frac{9\zeta(s)-\zeta(s)^3}{27}.
\]
For the first term of $L$, iterating $1/(s+1)=\zeta(s)/3+(2\zeta(s)/3)/(s+1)$ four times and subtracting $\zeta(s)^4/(81(s+1))$ gives
\[
\left(1-\frac{\zeta(s)^4}{81}\right)\frac1{s+1}
=\frac{\zeta(s)}{3}+\frac{2\zeta(s)^2}{9}+\frac{4\zeta(s)^3}{27}+\frac{8\zeta(s)^4}{81}+\frac{15\zeta(s)^4}{81}\,\frac1{s+1}.
\]
Subtracting these two expressions and multiplying by $10/7$ cancels the $\zeta(s)$ term (since $f(0)=0$) and yields
\[
\widehat f_{\mathrm{a}}(s)=(1-\widehat f_{\mathrm{r}}(s))L(s)
=\frac{1}{567}\left(180\zeta(s)^2+150\zeta(s)^3+80\zeta(s)^4+150\zeta(s)^4\frac1{s+1}\right).
\]
Every coefficient is nonnegative, and appending a fifth stage of rate one realizes $\zeta(s)^4/(s+1)$ as $\widehat h_5(s)$. We thus obtain a five-stage chain with holding rates $(3,3,3,3,1)$, absorption masses $(y_1,\ldots,y_5)=(0,180,150,80,150)/567$, and return mass $z_4=1/81=7/567$. Conditional on reaching stage~4, the chain returns to stage~1 with probability $z_4/\sigma_4=7/237$, is absorbed with probability $y_4/\sigma_4=80/237$, and advances to stage~5 with probability $\sigma_5/\sigma_4=150/237$.
\end{example}

In the example, a single return mass cancels both nonreal poles and leaves us with nonnegative absorption masses. To achieve both properties in general, we shall begin with $N$ stages of a common rate $b$ and allow returns only near the end of this part of the line. The early absorption masses will then be determined by $f$ alone. We first choose $b$ so that these masses are nonnegative for every $N$ and then, keeping $b$ fixed, choose the return masses so small that the remaining absorption masses stay nonnegative as well.

\subsection{Choosing the holding rate and the return probabilities}\label{sec:failed}

Assume henceforth that \textup{(ii)} of Theorem~\ref{th:main} holds. Since $L$ tends to zero along the positive real axis and is bounded on the closed right half-plane, partial fractions give
\begin{equation}\label{modes}
f(t)=\sum_\lambda e^{\lambda t}P_\lambda(t),
\end{equation}
where $\lambda$ runs over the distinct poles, all with negative real part, and $1+\deg P_\lambda$ is the multiplicity of $\lambda$. We use this entire extension of $f$ to define its derivatives at zero. The rightmost pole, which we denote by $-a$, is real by conjugacy. Since $f$ is positive and all other terms decay faster, the leading coefficient of $P_{-a}$ is positive.

To determine the probability of absorption at each of the initial stages, it is convenient to remove one exponential holding time at a time. For a smooth function $g$ and rate $b>0$, put $U_b g=g+b^{-1}g'$. Integrating the derivative of $e^{bt}g(t)$ gives
\begin{equation}\label{peel}
g=\frac{g(0)}{b}\,e_b+e_b*U_b g .
\end{equation}
When $g$ is a density and $U_b g\ge0$, the first term describes absorption at the first jump. We shall also use the identity for functions of either sign. Writing $e_{i,b}=e_b^{*i}$ for the density of $\Erl(i,b)$ and $e_{0,b}$ for the unit mass at zero, we obtain by iteration
\begin{equation}\label{expand}
f=\sum_{k=0}^{N-1}\frac{(U_b^k f)(0)}{b}e_{k+1,b}
  + e_{N,b}*U_b^N f .
\end{equation}
We seek a single rate $b$ for which all the coefficients in this expansion are nonnegative, however large we take $N$ and even when $f$ vanishes at zero.

Nonnegativity of the coefficients in \eqref{expand} for all sufficiently large $b$ is due to Maier \cite[Section~5]{Ma91}. Sang\"uesa \cite{Sa10} studies the smallest admissible value of $b$. Their formulation is related to ours by the identity $b^k(U_b^k f)(0)=(e^{bt}f(t))^{(k)}|_{t=0}$. We give a direct proof that identifies the initial zeros and keeps the estimates uniform in $k$. The argument on bounded intervals is related to the Erlang extension of Horv\'ath and Telek \cite{HT15}. In their construction, the feedback blocks are chosen first, and the corresponding coefficients determine the initial probabilities on the added Erlang stages. Here we first choose a common rate $b$ for which the Erlang coefficients are nonnegative for every $k$, and then introduce returns to stage~1 within the first $N$ stages to cancel the nonreal poles.

\begin{lemma}\label{lem:positive}
Let $m=\min\{j\ge0:f^{(j)}(0)\ne0\}$. There is $b_0>0$ such that for every $b\ge b_0$,
\[
(U_b^k f)(0)=0\quad(0\le k<m),\qquad
(U_b^k f)(0)>0\quad(k\ge m).
\]
\end{lemma}
\begin{proof}
See Appendix~\ref{app:proofs}.
\end{proof}

Taylor expansion of $e^{bt}f(t)$ at zero gives $f=\sum_{k\ge0}(U_b^k f)(0)e_{k+1,b}/b$, and integration shows that the nonnegative weights sum to one. To replace this countable mixture of Erlang laws by a finite chain, we now allow returns to the first stage. In Example~\ref{ex:cos} a return at the fourth jump sufficed to cancel a conjugate pair of poles. In general we may need to allow returns from several stages, but they all contribute to the same subdensity $f_{\mathrm{r}}$. We choose the return masses jointly so that the single factor $1-\widehat f_{\mathrm{r}}$ has a zero at each nonreal pole of $L$ of multiplicity at least that of the pole.

List the real poles with multiplicities as $-a_1,\ldots,-a_r$, with $a=a_1\le\cdots\le a_r$. Fix $b>a_r$ as in Lemma~\ref{lem:positive}, large enough that
\[
|1+\lambda/b|<\rho=1-a/b
\qquad\text{for every nonreal pole }\lambda .
\]
Let $Q$ be the monic polynomial with roots $1+\lambda/b$ for the nonreal poles, repeated according to their multiplicities, taking $Q=1$ if there are none. Assigning mass $z_i$ to a return at jump $i$ for $2\le i\le N$ gives $f_{\mathrm{r}}=\sum_i z_i e_{i,b}$, so in terms of $x=1+s/b$ we have
\[
1-\widehat f_{\mathrm{r}}(s)=x^{-N}S_N(x),\qquad
S_N(x)=x^N-\sum_{i=2}^N z_i x^{N-i}.
\]
Since $x\ne0$ at the nonreal poles, $(1-\widehat f_{\mathrm{r}})L$ has no such poles exactly when $Q$ divides $S_N$.

This divisibility condition has a natural interpretation in positive realization theory. As we shall see in Section~\ref{sec:paths}, $S_N$ is the characteristic polynomial of a nonnegative companion matrix whose first row contains the return masses. Since $Q$ has no positive root, the existence of a multiple of $Q$ with positive leading coefficient and all other coefficients nonpositive follows from the theory of linear recurrences \cite[Lemma~4]{RR92}. See also \cite[Theorem~1]{BF17} and \cite{Ma91}.

For our purposes we need control over both the location and the size of the return masses. We shall confine them to a fixed number of stages at the end of the first $N$ stages and make their sum $o(\rho^N)$. The reason for this scale will become clear in Section~\ref{sec:success}, where the terms from which we subtract the contributions due to returns will be bounded below by a positive multiple of $\rho^N$. We state the lemma with a general $\tau$ in place of $\rho$ for use with several laws in Section~\ref{sec:commongen}.

\begin{lemma}\label{lem:weights}
Let $Q$ be a monic polynomial with real coefficients whose roots are all nonreal \textup{(}or $Q=1$\textup{)}, and let $0<\tau<1$ be such that every root of $Q$ has modulus less than $\tau$. There is an integer $M\ge0$ such that for all large $N$ one can choose $z_i=z_i(N)\ge0$, zero outside $N-M\le i\le N$, such that $S_N(x)=x^N-\sum_{i=2}^N z_i x^{N-i}$ satisfies
\[
Q\mid S_N,\qquad \sum_{i=2}^N z_i=o(\tau^N)\quad(N\to\infty).
\]
\end{lemma}
\begin{proof}
If $Q=1$, take $M=0$ and all weights zero. Otherwise put $d=\deg Q$. Since $Q$ is monic with no real roots, its homogenization, given by $y^dQ(x/y)$ for $y>0$ and by $x^d$ for $y=0$, is strictly positive on $[0,\infty)^2\setminus\{(0,0)\}$. By P\'olya's theorem \cite{Po28}, there is $k\ge0$ such that $W(x)=(1+x)^k Q(x)=\sum_{j=0}^M w_j x^j$ has $w_j>0$ for every $0\le j\le M:=d+k$.

Write $Q(x)=x^d+\sum_{j=0}^{d-1} c_j x^j$. Let $R_N(x)=\sum_{j=0}^{d-1} r_{N,j} x^j$ be the remainder of $x^N$ upon division by $Q$, and set $\bm r_N=(r_{N,0},\ldots,r_{N,d-1})^\top$. Multiplying $R_N$ by $x$ and replacing $x^d$ by $-\sum_{j=0}^{d-1} c_j x^j$ gives $R_{N+1}$, so $\bm r_{N+1}=\bm A\bm r_N$, where $\bm A$ is the $d\times d$ companion matrix of $Q$ with ones on the subdiagonal, last column $(-c_0,\ldots,-c_{d-1})^\top$, and zeros elsewhere. Since $R_0(x)=1$, we have $\bm r_N=\bm A^N\bm e_1$. Because $\det(x\bm I-\bm A)=Q(x)$, every eigenvalue of $\bm A$ is a root of $Q$ and has modulus less than $\tau$. Thus $\tau^{-1}\bm A$ has spectral radius strictly less than $1$, so $(\tau^{-1}\bm A)^N\to0$ and every coefficient of $R_N$ is $o(\tau^N)$ as $N\to\infty$.

Let $\kappa_N=o(\tau^N)$ be the largest absolute coefficient of $R_N$, put $w_{\min}=\min_{0\le j\le M} w_j>0$, and set $\delta_N=\kappa_N/w_{\min}=o(\tau^N)$. Since $\deg R_N<d\le M$, the polynomial $R_N+\delta_N W$ has degree at most $M$ and nonnegative coefficients, so we may write
\[
R_N(x)+\delta_N W(x)=\sum_{j=0}^M z_{N-j} x^j
\]
with $z_i\ge0$ for $N-M\le i\le N$, and set all other $z_i=0$. For $N\ge M+2$ no weight falls at $i=1$, and $S_N(x)=(x^N-R_N(x))-\delta_N W(x)$ is divisible by $Q$ with $\sum_{i=2}^N z_i=R_N(1)+\delta_N W(1)=o(\tau^N)$.
\end{proof}

\subsection{Constructing the successful attempt}\label{sec:success}

After the $N$ stages of rate $b$ we now append one stage for each real pole, counted with multiplicity. Our choice of return masses will allow us to express $f_{\mathrm{a}}=f-f_{\mathrm{r}}*f$ on this extended line. We then have to check that the resulting absorption masses are nonnegative, particularly near the end of the line where the returns affect them.

Take the weights of Lemma~\ref{lem:weights} with $\tau=\rho$ and put $f_{\mathrm{r}}=\sum_i z_i e_{i,b}$, so that only the last $M+1$ stages of rate $b$ can return to stage~1. In the expression for $f_{\mathrm{a}}$ we expand $f$ for $N$ steps by \eqref{expand} and the copy of $f$ in each $e_{i,b}*f$ for $N-i$ steps. When $i=N$ we leave $e_{N,b}*f$ unchanged. Since $e_{i,b}*e_{j,b}=e_{i+j,b}$, this gives
\begin{equation}\label{Aexp}
f_{\mathrm{a}}=\sum_{k=0}^{N-1} y_{k+1} e_{k+1,b}+e_{N,b}*g,\qquad
g=U_b^N f-\sum_i z_i U_b^{N-i} f ,
\end{equation}
where
\begin{equation}\label{early}
b y_{k+1}=(U_b^k f)(0)-\sum_{i\le k}z_i(U_b^{k-i}f)(0),
          \qquad 0\le k<N .
\end{equation}
The subtracted terms account for a first return at jump $i$ followed by a fresh start. For $k<N-M$ the sum is empty, so Lemma~\ref{lem:positive} gives $y_{k+1}\ge0$.

To see why the final $r$ stages suffice for the remainder $g$ in \eqref{Aexp}, observe that for any polynomial $P$ and rate $\mu>0$,
\begin{equation}\label{action}
U_\mu(e^{\lambda t}P(t))
=e^{\lambda t}\big((1+\lambda/\mu)P(t)+P'(t)/\mu\big).
\end{equation}
In particular $U_b-(1+\lambda/b)I$ differentiates the polynomial factor and divides it by $b$. Since $g=S_N(U_b)f$ and $Q$ divides $S_N$, every term of \eqref{modes} with a nonreal exponent disappears, including those from repeated poles.

For the remaining terms, each $U_{a_i}$ removes one copy of the pole $-a_i$ if still present, by \eqref{action}. Applying \eqref{peel} to $g$ in the order $a_r,\ldots,a_1$ and writing
\[
\Pi_j=\prod_{i=r-j+1}^{r}U_{a_i}\quad(0\le j\le r),
\qquad \Pi_0=I,
\]
we see that the remainder $\Pi_r g$ vanishes and obtain the additional absorption masses
\begin{equation}\label{late}
y_{N+j+1}=(\Pi_j g)(0)/a_{r-j},
\qquad 0\le j<r .
\end{equation}
Thus $f_{\mathrm{a}}$ has the expansion in \eqref{mass} with rates $b,\ldots,b,a_r,\ldots,a_1$.

It remains to check the signs of the masses near the end of the line. For $0\le j<r$ write
\[
w_j(k)=(U_b^k\Pi_j f)(0).
\]
The order $a_r,\ldots,a_1$ ensures that $\Pi_j f$ retains at least one copy of the pole $-a$ and that its polynomial has positive leading coefficient. Indeed, $U_\mu$ with $\mu>a$ multiplies that coefficient by $1-a/\mu>0$, whereas $U_a$ differentiates the polynomial and divides by $a$. Denote the degree and leading coefficient after $j$ steps by $m_j$ and $c_j$. As $|1+\lambda/b|<\rho$ for every other pole, the binomial expansion \eqref{term} in Appendix~\ref{app:proofs} gives
\begin{equation}\label{dominant}
w_j(k)\sim \frac{c_j}{(b-a)^{m_j}}\, k^{m_j}\rho^k
\quad(k\to\infty).
\end{equation}

Since all the operators commute, the signs still to be checked in \eqref{early} and \eqref{late} are those of
\[
w_j(k)-\sum_{i\le k} z_i w_j(k-i),
\]
with $j=0$ for $N-M\le k<N$, and $0\le j<r$ for $k=N$. As $b$ and $M$ are fixed, there are only finitely many pairs $(j,N-k)$ to check. Since $\rho^k\ge\rho^N$, \eqref{dominant} bounds the first term below by $c\rho^N$ with a common $c>0$ for all large $N$. In the sum we have $0\le k-i\le M$, so its absolute value is at most
\[
\max_{\substack{0\le j<r\\0\le u\le M}}|w_j(u)|
\sum_i z_i=o(\rho^N).
\]
All these masses, including $y_{N+r}$, are therefore positive for large $N$.

\begin{proof}[Completion of the proof of Theorem~\ref{th:main}]
The implication \textup{(i)}$\Rightarrow$\textup{(ii)} follows from Lemma~\ref{lem:bound}, and \textup{(iii)} implies \textup{(i)} by definition. Under \textup{(ii)}, fix $\varepsilon>0$ and take $N$ large enough that the masses constructed above are nonnegative, $y_{N+r}>0$ and $q=\sum_i z_i<\min\{\varepsilon,1\}$. Since $f_{\mathrm{a}}=f-f_{\mathrm{r}}*f$, integration gives $\sum_i y_i=1-q$. By Section~\ref{sec:attempt} these masses define a feedback Cox chain with the prescribed holding rates and return probability.

The absorption density of this chain and the given density $f$ both solve \eqref{renew}. Any two integrable solutions differ by a function $\psi$ satisfying $\psi=f_{\mathrm{r}}*\psi$, giving $\|\psi\|_1\le q\|\psi\|_1$. Since $q<1$, we have $\psi=0$ and the two densities coincide, proving \textup{(iii)} and the additional assertion.
\end{proof}

For a fixed law with a nonreal pole, the minimum number of stages needed to make the probability of feedback smaller than $\varepsilon$ grows logarithmically in $1/\varepsilon$ as $\varepsilon\downarrow0$.

\begin{proposition}\label{pr:size}
Let $\lambda$ be a nonreal pole of a PH law. Every feedback Cox representation of the law with $n$ stages and probability $q$ of ever returning to stage~1 \textup{(}as in Theorem~\ref{th:main}\textup{)} satisfies
\begin{equation}\label{size}
q\ge\left(\frac{|\operatorname{Im}\lambda|}{|\lambda|}\right)^{n}.
\end{equation}
Conversely, there is a constant $C$ depending only on the law such that for every $0<\varepsilon<1$ the law has a feedback Cox representation with $q<\varepsilon$ and at most $C(1+\log(1/\varepsilon))$ stages.
\end{proposition}
\begin{proof}
By \eqref{mass} the transforms $\widehat f_{\mathrm{a}}$ and $\widehat f_{\mathrm{r}}$ have only real poles. The identity $(1-\widehat f_{\mathrm{r}})L=\widehat f_{\mathrm{a}}$ holds for the rational continuations of the transforms. Since $L$ has a pole at $\lambda$, we must have $\widehat f_{\mathrm{r}}(\lambda)=1$. For every rate $b>0$,
\[
\left|1+\frac\lambda b\right|^2=1+\frac{2\operatorname{Re}\lambda}b+\frac{|\lambda|^2}{b^2}
   \ge1-\frac{(\operatorname{Re}\lambda)^2}{|\lambda|^2}=\frac{(\operatorname{Im}\lambda)^2}{|\lambda|^2},
\]
so each factor of $\widehat h_i(\lambda)=\prod_{j\le i}b_j/(b_j+\lambda)$ has modulus at most $|\lambda|/|\operatorname{Im}\lambda|$. Hence
\[
1=|\widehat f_{\mathrm{r}}(\lambda)|\le\sum_{i=2}^n z_i\left(\frac{|\lambda|}{|\operatorname{Im}\lambda|}\right)^i
  \le q\left(\frac{|\lambda|}{|\operatorname{Im}\lambda|}\right)^n .
\]

For the converse keep $b$ fixed. By the construction above there is $N_0$ such that every $N\ge N_0$ gives a representation with $N+r$ stages and $q<\rho^N$. Take the least $N\ge N_0$ with $\rho^N\le\varepsilon$.
\end{proof}

For the law in Example~\ref{ex:cos}, group up to $k$ successive attempts into a single attempt, stopping at the first success. A return now requires all $k$ attempts to fail, so $q=81^{-k}$ and $\widehat f_{\mathrm{r}}(s)=(\zeta(s)^4/81)^k$, where again $\zeta(s)=3/(s+3)$. We can realize this law with $4k$ stages of rate three followed by one of rate one, allowing returns only from stage $4k$. Indeed,
\[
1-\Big(\frac{\zeta(s)^4}{81}\Big)^k=\Big(1-\frac{\zeta(s)^4}{81}\Big)\sum_{j=0}^{k-1}\Big(\frac{\zeta(s)^4}{81}\Big)^j
\qquad\text{and}\qquad \frac1{s+1}=\frac{\zeta(s)}{3}+\frac{2\zeta(s)}{3}\,\frac1{s+1}.
\]
Multiplying the first identity by $L$ gives the new $\widehat f_{\mathrm{a}}$ in terms of the one in Example~\ref{ex:cos}. Iterating the second identity moves each contribution involving $1/(s+1)$ to the final stage, introducing only nonnegative coefficients at the intermediate stages. This gives $q=81^{-k}$ with $4k+1$ stages.

\begin{remark}
Given the partial fraction expansion of $L$ and exact comparisons, one can find a representation algorithmically by enumeration without determining an explicit threshold $b_0$ in Lemma~\ref{lem:positive}. For a prescribed $\varepsilon>0$, try positive integer pairs $(b,N)$ in order of increasing $b+N$. Whenever $b>a_r$ satisfies the strict pole inequalities of Section~\ref{sec:failed}, determine $M$ as in the proof of Lemma~\ref{lem:weights} (when $Q\ne1$, find $k$ by successively multiplying $Q$ by $1+x$ until all coefficients are strictly positive). If $N\ge M+2$, construct the weights of Lemma~\ref{lem:weights} and check that the masses in \eqref{early} and \eqref{late} are nonnegative, that the last is positive and that $\sum_i z_i<\min\{\varepsilon,1\}$. These tests eventually succeed, since for one sufficiently large integer $b$ they succeed for all large $N$.
\end{remark}

\section{Further consequences of the construction}\label{sec:consequences}

We first consider the durations of the successive attempts. The successful attempt has a particularly simple distribution, and we shall see that a single geometric sum accounts for the time spent on all the failed attempts. We then reverse the paths of the chain to study when several laws admit a simultaneous positive realization with a common unicyclic generator. Finally, we apply the result to the absorption laws from the different states of one chain.

Given the stage of absorption, the duration of the successful attempt is a sum of independent exponential times. We call a law \emph{acyclic} if it is a finite mixture of laws of nonempty sums of independent exponential times, whose rates may differ. When all poles are real, the construction immediately recovers the classical characterization of these laws \cite{Cu82,OC91}.

\begin{corollary}\label{cor:acyclic}
A PH law is acyclic if and only if all its poles are real. In this case it admits a feedback Cox representation without returns.
\end{corollary}
\begin{proof}
The transform of a sum of independent exponential times is a product of transforms of exponential laws, so taking a finite mixture can give only real poles. Conversely, when all poles are real we have $Q=1$ in Section~\ref{sec:failed}, and Lemma~\ref{lem:weights} gives $z_i=0$ for every $i$. Thus $q=0$ and the first attempt succeeds with probability one. Conditioning on the stage of absorption gives the required mixture by \eqref{mass}.
\end{proof}

When returns are needed, the duration of the successful attempt still has an acyclic law, but we must also account for the time spent on the failed attempts. Maier and O'Cinneide \cite{MO92} showed that the PH class can be generated from exponential laws and the unit mass at zero by closing under finite mixtures, convolutions and geometric sums. For discrete PH laws, Maier \cite[Proposition~3.1]{Ma93} showed that the construction can be arranged so that each branch involves at most two geometric mixture operations. For laws on $(0,\infty)$ the decomposition into attempts shows that a single geometric sum suffices, and that we can prescribe a particularly simple form for the law of its summands.

\begin{corollary}\label{cor:geom}
A probability law on $(0,\infty)$ is phase-type if and only if it is the law of
\begin{equation}\label{geom}
V+\sum_{\ell=1}^{J} Z_\ell,\qquad
\PP(J=k)=(1-q)q^k,\quad k\ge0,
\end{equation}
where $0\le q<1$, the variables $V,J,Z_1,Z_2,\ldots$ are independent, $V$ has an acyclic law and the $Z_\ell$ have a common law that is a finite mixture of Erlang laws of the same rate. The parameter $q$ can be taken arbitrarily small, with the same value as the probability of ever returning to stage~1 in Theorem~\ref{th:main}.
\end{corollary}
\begin{proof}
Take the chain constructed in Theorem~\ref{th:main} and let $J$ count the failed attempts before absorption. By the strong Markov property, the joint density of $k$ failures of durations $t_1,\ldots,t_k$ followed by a success of duration $u$, including the event $J=k$, is
\[
f_{\mathrm{r}}(t_1)\cdots f_{\mathrm{r}}(t_k)f_{\mathrm{a}}(u).
\]
Its integral is $q^k(1-q)$. For $q>0$, conditioning on $J=k$ gives independent durations with densities $f_{\mathrm{r}}/q$ for each failure and $f_{\mathrm{a}}/(1-q)$ for the success. These laws do not depend on $k$, so we may draw the durations independently of $J$. Since the holding rates up to the last possible return have a common value $b$, the former law mixes $\Erl(i,b)$ with weights $z_i/q$, while the latter is acyclic by \eqref{mass}. This gives \eqref{geom}, with $V$ the duration of the successful attempt. When $q=0$ the sum is empty and the unused $Z_\ell$ may have any common Erlang law.

Conversely, to realize \eqref{geom}, choose a route of exponential stages for $V$ according to its mixture weights. At the end of this route stop with probability $1-q$ or select an Erlang route with probability $q$, using the mixture weights of $Z_1$. Repeat this rule at the end of each subsequent route, alternating between two copies of the finite list of Erlang routes to avoid jumps from a state to itself. These choices determine the outgoing rates of a finite Markov chain, and absorption is certain since $q<1$.
\end{proof}

\subsection{Path reversal and unicyclic representations}\label{sec:paths}

In the forward chain all returns have a common destination. Reading the paths backwards turns this destination into the common source of all jumps to higher stages. This gives the \emph{unicyclic} form of O'Cinneide \cite{OC99}. Throughout, we use the term \emph{unicyclic} in the sense of He and Zhang \cite[equation~(2.2)]{HZ05}, so that several cycles may be present, all passing through stage~1. The initial stage is random and from stage $i>1$ the chain moves to $i-1$. From stage~1 it can jump to any higher stage or be absorbed, with positive probability of absorption. We allow any of the rates from stage~1 to higher stages to vanish. Equivalently, the transient generator is lower bidiagonal apart from its first row and only its first row sum is nonzero.

He and Zhang showed that a unicyclic representation of the original order need not exist and asked whether some finite order suffices \cite[p.~482]{HZ05}. The decomposition in Section~\ref{sec:attempt} gives an affirmative answer.

\begin{corollary}\label{cor:uni}
Every PH law on $(0,\infty)$ admits a unicyclic representation.
\end{corollary}
\begin{proof}
Read the successful attempt backwards, followed by the failed attempts in reverse order. Using the notation of Section~\ref{sec:attempt}, the reversed path starts with distribution $\bm\beta$, where $\beta_i=y_i/(1-q)$. Each time stage~1 is completed, stop with probability $1-q$ or jump to stage $i\ge2$ with probability $z_i$. This gives the transient generator $\bm U$ with entries
\begin{equation}\label{revgen}
U_{ii}=-b_i\quad(1\le i\le n),\qquad U_{i,i-1}=b_i,\quad U_{1i}=b_1z_i\quad(2\le i\le n),
\end{equation}
with all other entries zero. The first descent has density $f_{\mathrm{a}}/(1-q)$, since reversing the order of the exponential holding times preserves their sum. For $q>0$ each further descent has density $f_{\mathrm{r}}/q$, and the number of further descents is geometric as in \eqref{geom}, independently of their durations. This gives the desired law, also when $q=0$ and the first descent ends in absorption.
\end{proof}

The relation between the two representations can also be expressed in terms of the expected occupation times. Since each attempt reaches $i$ with probability $\sigma_i$, the expected time spent there before absorption is $\mu_i=\sigma_i/((1-q)b_i)$. Writing $\bm T$ for the forward generator and $\bm\Delta=\diag(\mu_1,\ldots,\mu_n)$, we obtain from the routing probabilities
\[
\bm U=\bm\Delta^{-1}\bm T^\top\bm\Delta,\qquad
\bm\beta=(-\bm T\one)^\top\bm\Delta.
\]

Conversely, every unicyclic generator has the form \eqref{revgen} with $b_i=-U_{ii}>0$, $z_i=U_{1i}/b_1$ for $i\ge2$ and $q=\sum_{i=2}^n z_i<1$. In the construction of Section~\ref{sec:success}, the leading block of $\bm U$ of order $N$ is $b(\bm C-\bm I)$, where $\bm C$ is the nonnegative companion matrix with first row $(0,z_2,\ldots,z_N)$, ones on the subdiagonal and zeros elsewhere. The characteristic polynomial of $\bm C$ is $S_N$ from Section~\ref{sec:failed}, so
\begin{equation}\label{det}
\det(s\bm I-\bm T)=\det(s\bm I-\bm U)=b^N S_N(1+s/b)\prod_{i=1}^{r}(s+a_i).
\end{equation}
Thus the divisibility in Lemma~\ref{lem:weights} places the nonreal poles in the spectrum with at least their prescribed multiplicities. In Example~\ref{ex:cos} the determinant is $(s+1)((s+3)^4-1)$, with the factors $s+2$ and $s+4$ cancelling from the transform.

\subsection{Existence and order of a common generator}\label{sec:commongen}

Once the holding rates are fixed, the return masses alone determine the reversed generator, while the absorption masses determine the initial row. This suggests a way to construct simultaneous positive realizations with a common generator and exit column. If we can choose the same return masses for several densities, we can represent them all by varying only $\bm\beta$.

There is, however, a restriction on the laws that can share a unicyclic generator. Every path to absorption visits stage~1, so the part of the chain containing the cycles places a common lower bound on the rightmost poles.

\begin{theorem}\label{th:common}
Let $L_1,\ldots,L_d$ be the Laplace transforms of PH laws on $(0,\infty)$, with rightmost poles $\xi_1,\ldots,\xi_d$. There is a unicyclic generator that represents all of these laws, with only the initial row depending on the law, if and only if every nonreal pole $\lambda$ of any of the transforms satisfies
\begin{equation}\label{gap}
\operatorname{Re}\lambda < \min_{1\le j\le d}\xi_j .
\end{equation}
\end{theorem}
\begin{proof}
Suppose first that such a generator exists and let $\ell$ be the largest stage accessible in one jump from stage~1, taking $\ell=1$ if no such jump is possible. Stages $1,\ldots,\ell$ form an irreducible block with spectral bound $\gamma$, while the remaining diagonal block, if present, is triangular. Every nonreal pole is therefore an eigenvalue of the first block and has real part strictly below $\gamma$ by Perron--Frobenius. Since every path to absorption visits stage~1, all states in the first block are reachable from the initial distribution of each law. By Lemma~\ref{lem:bound}, the generator obtained by deleting unreachable states for law $j$ has spectral bound $\xi_j$, so $\xi_j\ge\gamma$.

Conversely, take the union of the poles, using the largest multiplicity of each pole across the family, and order the real poles as in Section~\ref{sec:failed}. Choose a common $b>a_r$ large enough for Lemma~\ref{lem:positive} to hold for all the densities. By \eqref{gap} we may also require
\[
|1+\lambda/b|<\rho_*:=1+(\min_j\xi_j)/b
\qquad\text{for every nonreal pole }\lambda .
\]
Applying Lemma~\ref{lem:weights} to the polynomial $Q$ formed from this list of nonreal poles, with $\tau=\rho_*$, gives common return masses with $q=o(\rho_*^N)$. We use the same line of rates $b,\ldots,b,a_r,\ldots,a_1$ for every density.

Fix one density $f$ with rightmost pole $\xi$ and put $\rho_f=1+\xi/b$. Equations \eqref{early} and \eqref{late} give its absorption masses. Since $\rho_f\ge\rho_*$, we have $q=o(\rho_f^N)$, so the sign argument for \eqref{early} is unchanged. For \eqref{late}, as long as $\Pi_j f$ retains a copy of the pole $\xi$, the leading coefficient stays positive and \eqref{dominant} applies with $\rho_f$ in place of $\rho$. Indeed, rates greater than $-\xi$ multiply the leading coefficient by a positive factor, and each use of the rate $-\xi$ reduces the degree by one. Once the last copy is removed, all other real poles of $f$ have already been removed by the descending order of the rates. The nonreal terms vanish in $g=S_N(U_b)f$, so $\Pi_j g=0$ from then on.

Thus for all sufficiently large $N$ the masses are nonnegative for every law in the family, and integration shows that the absorption masses sum to $1-q$ for each law. Even if the final absorption mass vanishes, $\beta_i=y_i/(1-q)$ still defines an initial row and the descent argument in Corollary~\ref{cor:uni} applies directly. The same generator therefore works for the entire family.
\end{proof}

For instance, the law in Example~\ref{ex:cos} and an exponential law of rate $c>0$ admit a common unicyclic generator exactly when $c<3$. For $c=2$ the five stages of that example suffice. The initial row $(0,180,150,80,150)/560$ gives the law of Example~\ref{ex:cos}, while $\bm\beta=(27,9,3,1,0)/40$ gives the exponential law since $\bm\beta\bm U=-2\bm\beta$.

To determine whether both laws can be represented with fewer than five stages, we return to the block decomposition in the proof of Theorem~\ref{th:common}. The nonreal poles constrain the size of the block containing all cycles, while some real poles require further stages outside this block. Counting these contributions separately gives the following bound.

\begin{proposition}\label{pr:order}
In the setting of Theorem~\ref{th:common} put $\xi_*=\min_j\xi_j$. Let $r_*$ count the real poles in $[\xi_*,0)$, each with its largest multiplicity across the family. If a common unicyclic generator has order $n$, then for each nonreal pole $\lambda$ of any member,
\begin{equation}\label{lower}
n\ge r_*-1+
\left\lceil\frac{\pi}
{\arctan\big((\xi_*-\operatorname{Re}\lambda)/|\operatorname{Im}\lambda|\big)}
\right\rceil .
\end{equation}
\end{proposition}
\begin{proof}
As in the proof of Theorem~\ref{th:common}, the first $\ell$ stages form an irreducible block with spectral bound $\gamma\le\xi_*$. This block has eigenvalue $\lambda$, so $\ell\ge3$. The sector bound of Dmitriev and Dynkin \cite{DD45} and O'Cinneide \cite{OC91}, in the form given by Commault and Mocanu \cite[Theorem~6, p.~574]{CM03}, gives
\[
\tan(\pi/\ell)\le\frac{\gamma-\operatorname{Re}\lambda}{|\operatorname{Im}\lambda|}
\le\frac{\xi_*-\operatorname{Re}\lambda}{|\operatorname{Im}\lambda|}.
\]
It follows that $\ell$ is at least the ceiling in \eqref{lower}. By the resolvent formula, every pole must occur as an eigenvalue of the generator with at least its pole multiplicity. The first block can supply at most one of the $r_*$ eigenvalues counted above, since the only possibility is $\gamma=\xi_*$ and $\gamma$ is simple. Hence $n-\ell\ge r_*-1$.
\end{proof}

For the law in Example~\ref{ex:cos} and an exponential law of rate $1<c<3$, the poles $-1$ and $-c$ give $r_*=2$, so that $n\ge1+\lceil\pi/\arctan(3-c)\rceil$. At $c=2$ the five stages constructed above are therefore minimal, while the required order tends to infinity as $c$ increases to three.

\subsection{Stochastic intertwining}\label{sec:intertwining}

Suppose now that the laws we wish to represent arise by varying the initial distribution of a given Markov chain. In the terminology of O'Cinneide \cite{OC89} and He and Zhang \cite[Section~3]{HZ05}, $\bm U$ \emph{PH-majorizes} $\bm T$ if it represents all absorption laws obtained by varying the initial row of $\bm T$. It suffices to consider the individual starting states, since any initial row gives a mixture of the corresponding laws.

We shall compare the two chains through a row-stochastic matrix $\bm P$ satisfying $\bm T\bm P=\bm P\bm U$. This relation extends to $e^{\bm Tt}\bm P=\bm Pe^{\bm Ut}$ for every $t\ge0$ and has a simple probabilistic meaning. Let $X$ be the chain with generator $\bm T$ started from state $i$, and let $Y$ be the chain with generator $\bm U$ started from the distribution in row $i$ of $\bm P$. Then for every time $t$ and every transient state $j$ of $Y$,
\[
\PP(Y_t=j)=\sum_{k}\PP(X_t=k)P_{kj} ,
\]
where the sum is over the transient states of $X$. Thus the law of $Y$ at any time is obtained from that of $X$ by applying the same matrix $\bm P$. Summing over $j$ shows that the two absorption times have the same law. Matrices of this kind link the two processes in the theory of Markov functions of Rogers and Pitman \cite{RP81} and in the duality of Diaconis and Fill \cite{DF90}. In a related setting, Miclo \cite[Theorem~1.2]{Mi10} represents the absorption time of a chain that is irreducible and reversible outside the absorbing state as a mixture of sums of independent exponential times, with rates given by the Dirichlet eigenvalues. The corresponding intertwining is given in \cite[Lemma~5.3]{Mi10}.

He, Zhang and Xue \cite[Theorem~6 and Corollary~1]{HZX11} showed that every PH generator with only real eigenvalues is PH-majorized by a Coxian generator. We characterize the existence of a unicyclic generator that PH-majorizes $\bm T$ even when the absorption laws have nonreal poles.

A generator is \emph{PH-simple} if distinct initial distributions give distinct absorption laws. For a fixed unicyclic $\bm U$, the equivalence between PH-majorization and stochastic intertwining follows from O'Cinneide's criterion for PH-simple generators \cite{OC89,HZ05}. We defer that short argument to Appendix~\ref{app:proofs} and combine it with Theorem~\ref{th:common} to decide when such a $\bm U$ exists.

\begin{theorem}\label{th:inter}
Let $\bm T$ be a transient generator of order $d$. For $1\le i\le d$ let $L_i$ be the Laplace transform of the absorption time from state $i$, and let $\xi_i$ be its rightmost pole. The following are equivalent.
\begin{enumerate}
\item[\textup{(i)}] For some unicyclic generator $\bm U$ there is a row-stochastic matrix $\bm P$ such that $\bm T\bm P=\bm P\bm U$.
\item[\textup{(ii)}] $\bm T$ is PH-majorized by a unicyclic generator.
\item[\textup{(iii)}] Every nonreal pole $\lambda$ of any $L_i$ satisfies $\operatorname{Re}\lambda<\min_j\xi_j$.
\end{enumerate}
For each fixed $\bm U$ in \textup{(ii)}, the matrix $\bm P$ in \textup{(i)} is unique and
\begin{equation}\label{image}
\operatorname{im}\bm P=\mathcal K,\qquad
\mathcal K=\operatorname{span}\{\one,\bm T\one,\ldots,\bm T^{d-1}\one\}.
\end{equation}
\end{theorem}
\begin{proof}
Since \textup{(ii)} asks for a common unicyclic generator for $L_1,\ldots,L_d$, the equivalence of \textup{(ii)} and \textup{(iii)} follows directly from Theorem~\ref{th:common}. The remaining assertions---the equivalence of \textup{(i)} and \textup{(ii)} for a fixed $\bm U$, the uniqueness of $\bm P$, and \eqref{image}---are proved in Appendix~\ref{app:proofs}.
\end{proof}

We can test condition \textup{(iii)} directly from $\bm T$. To identify the nonreal poles, observe that the union of the poles of $L_1,\ldots,L_d$ is the spectrum of the restriction $\bm T_{\mathcal K}$ of $\bm T$ to $\mathcal K$. Indeed,
\[
(s\bm I-\bm T)^{-1}(-\bm T\one)=\one-s(s\bm I-\bm T)^{-1}\one ,
\]
and the resolvent applied to $\one$ can be computed on $\mathcal K$. Conversely, if $\bm w$ is a nonzero left eigenvector of $\bm T_{\mathcal K}$ at $\lambda$ over $\mathbb C$, then $\bm w\one\ne0$ since $\one$ is cyclic on $\mathcal K$. Hence $\bm w(s\bm I-\bm T_{\mathcal K})^{-1}\one=(\bm w\one)/(s-\lambda)$, and since $\lambda\ne0$, some $L_i$ has a pole at $\lambda$.

To find $\min_i\xi_i$, recall from Lemma~\ref{lem:bound} that $\xi_i$ is the largest spectral bound among the transient classes reachable from $i$. Every state can reach a final transient class, that is, one with no transitions to other transient classes. Since starting in such a class gives its own spectral bound, $\min_i\xi_i$ is the least spectral bound among the final transient classes.

\begin{corollary}\label{cor:intertwine}
Every irreducible transient generator $\bm T$ is PH-majorized by a unicyclic generator $\bm U$ of some finite order. There is a row-stochastic matrix $\bm P$ such that
\[
\bm T\bm P=\bm P\bm U .
\]
\end{corollary}
\begin{proof}
By Lemma~\ref{lem:bound}, irreducibility makes the spectral bound the rightmost pole for every starting state. As all other eigenvalues have smaller real part by Perron--Frobenius, condition \textup{(iii)} of Theorem~\ref{th:inter} holds.
\end{proof}

For a reducible generator the existence of such an intertwining can depend on a single rate. Consider
\[
\bm T_c=\begin{pmatrix}
-1&1&0&0\\0&-1&1&0\\1/8&0&-1&0\\0&0&0&-c
\end{pmatrix},\qquad c>1/2 .
\]
From state~1 the transform is $L_1(s)=\frac78\big((s+1)^3-\frac18\big)^{-1}$. Since $L_i(s)=(s+1)^{i-1}L_1(s)$ for $i=2,3$, all three transforms have poles $-1/2$ and $-5/4\pm\mathrm i\sqrt{3}/4$. From state~4 the absorption time is exponential with rate $c$, so $\xi_*=-c$. By Theorem~\ref{th:inter}, a unicyclic generator $\bm U$ PH-majorizing $\bm T_c$ exists exactly when $c<5/4$. In that case the real poles $-1/2$ and $-c$ give $r_*=2$, and Proposition~\ref{pr:order} shows that the order $n$ of $\bm U$ satisfies
\[
n\ge
1+\left\lceil\frac{\pi}{\arctan\big((5-4c)/\sqrt{3}\big)}\right\rceil .
\]
As $c\uparrow5/4$, the least possible order of $\bm U$ tends to infinity although $\bm T_c$ has only four states.

\appendix
\section{Deferred proofs}\label{app:proofs}

We collect here the proofs of Lemmas~\ref{lem:bound} and~\ref{lem:positive} and the remaining assertions of Theorem~\ref{th:inter}. The corresponding connections with the literature are discussed in Sections~\ref{sec:proof} and~\ref{sec:consequences}.

\begin{proof}[Proof of Lemma~\ref{lem:bound}]
Reachability implies that $\bm\alpha e^{\bm Tt}$ is strictly positive entrywise for every $t>0$. Since absorption occurs with probability one, $\bm t=-\bm T\one\ge0$ is nonzero, giving $f(t)>0$ by \eqref{ph}. Choose $c>\max_i|T_{ii}|$, so that $\bm T+c\bm I$ is nonnegative with strictly positive diagonal entries and every irreducible block is primitive. By Perron--Frobenius \cite{Se81}, the spectral bound $-\gamma$ of $\bm T$ admits a right eigenvector $\bm v$ with $0\le\bm v\le\one$ and $\bm v\ne0$, and every other distinct eigenvalue has strictly smaller real part. Since $\bm\alpha e^{\bm Tt}$ is strictly positive entrywise and $\bm v$ is nonnegative and nonzero, we have $\bm\alpha e^{\bm Tt}\bm v>0$ for $t>0$, and hence
\[
\bm\alpha e^{\bm Tt}\one\ge\bm\alpha e^{\bm Tt}\bm v
      =e^{-\gamma t}\bm\alpha\bm v>0 .
\]
If $-\gamma$ were absent from the poles of $L$, partial fractions would give a survival probability $o(e^{-\gamma t})$, contradicting this inequality.
\end{proof}

\begin{proof}[Proof of Lemma~\ref{lem:positive}]
Put $u=k/b$ and first consider $0\le u\le T$ for fixed $T>0$. For an entire function $\varphi(t)=\sum_{j\ge0}c_j t^j$ we have
\[
(U_b^k\varphi)(0)=\sum_{j\ge0} c_j\frac{(k)_j}{b^j},
\qquad (k)_j=k(k-1)\cdots(k-j+1),
\]
with $(k)_0=1$ and $(k)_j=0$ for $j>k$. For each fixed $j$ the product $\prod_{\ell=0}^{j-1}(u-\ell/b)$ differs from $u^j$ by $o(1)$ uniformly on $[0,T]$. At $u=k/b$ both are bounded in modulus by $T^j$. Since $\sum_j|c_j|T^j<\infty$,
\[
\sup_{0\le k\le bT}|(U_b^k\varphi)(0)-\varphi(k/b)|\longrightarrow0 .
\]

The difficulty in applying this estimate directly to $f$ is that the absolute error may exceed $f(k/b)$ near the origin. We therefore write $f(t)=t^m\varphi(t)$, where $\varphi$ is entire and $\varphi(0)=f^{(m)}(0)/m!>0$ by positivity of $f$ to the right of zero. For $k<m$ the coefficient vanishes, while for $k\ge m$ the expansion gives exactly
\[
(U_b^k f)(0)=\frac{(k)_m}{b^m}(U_b^{k-m}\varphi)(0).
\]
The last factor is $\varphi((k-m)/b)+o(1)$ uniformly for $m\le k\le bT$, and hence is strictly positive for all sufficiently large $b$ since $\min_{[0,T]}\varphi>0$.

To treat large values of $u$, take $b\ge 2\max_\lambda|\lambda|$ and put $\rho=1-a/b$. Dividing by $\rho^k$, the factor corresponding to the rightmost pole, we obtain from the binomial formula
\begin{equation}\label{term}
\rho^{-k}\big[U_b^k(t^j e^{\lambda t})\big]_{t=0}
=\frac{(k)_j}{b^j}(1+\lambda/b)^{-j}
   \left(\frac{1+\lambda/b}{\rho}\right)^k .
\end{equation}
For $\lambda\ne-a$ we have $b\log(|1+\lambda/b|/\rho)\to\operatorname{Re}\lambda+a<0$. As there are only finitely many poles, we can choose $\eta>0$ such that the last factor has modulus at most $e^{-\eta u}$ for all sufficiently large $b$ and every $k$. Since $|1+\lambda/b|\ge1/2$, the total contribution of these poles to $\rho^{-k}(U_b^k f)(0)$ is bounded in modulus by $C(1+u^D)e^{-\eta u}$ with $C,D$ independent of $b$. This contribution is zero if there are no other poles.

Writing $P_{-a}(t)=\sum_{j=0}^p d_jt^j$, we are left with the contribution
\[
\sum_{j=0}^p d_j\rho^{-j}\prod_{\ell=0}^{j-1}(u-\ell/b).
\]
This polynomial in $u$ has leading coefficient $d_p\rho^{-p}\ge d_p>0$ and uniformly bounded lower coefficients. Hence for all sufficiently large $u$ it is at least $d_p u^p/2$, also when $p=0$. We can therefore choose $T$ independently of $b$ so that this lower bound exceeds $C(1+u^D)e^{-\eta u}$ for $u\ge T$. Increasing the threshold for $b$ to cover $[0,T]$ completes the proof.
\end{proof}

\begin{proof}[Proof of Theorem~\ref{th:inter} \textup{(}fixed $\bm U$\textup{)}]
Suppose \textup{(i)} holds and put $\bm v=-\bm U\one$. Since $\bm P\one=\one$, we have $-\bm T\one=-\bm T\bm P\one=-\bm P\bm U\one=\bm P\bm v$. The relation $\bm T\bm P=\bm P\bm U$ extends to powers and hence to exponentials. For every initial row $\bm\alpha$ of $\bm T$,
\[
\bm\alpha e^{\bm Tt}(-\bm T\one)=\bm\alpha e^{\bm Tt}\bm P\bm v=(\bm\alpha\bm P)e^{\bm Ut}\bm v ,
\]
and $\bm\alpha\bm P$ is a probability row. Thus the same $\bm U$ satisfies \textup{(ii)}.

Conversely, suppose $\bm U$ satisfies \textup{(ii)} and, for each starting state of $\bm T$, choose an initial row for $\bm U$ giving the same absorption law. Stacking these rows into $\bm P$ and writing $\bm v=-\bm U\one=b_1(1-q)\bm e_1$, we obtain from equality of the densities
\[
e^{\bm T t}(-\bm T\one)=\bm P e^{\bm U t}\bm v .
\]
Differentiating yields $(\bm T\bm P-\bm P\bm U)e^{\bm U t}\bm v=0$. If $\bm U$ has order $n$, the columns $\bm v,\bm U\bm v,\ldots,\bm U^{n-1}\bm v$ form an upper triangular matrix with positive diagonal by \eqref{revgen}. Taking successive derivatives at zero gives $\bm T\bm P=\bm P\bm U$. The same basis shows that distinct initial rows give distinct densities, so $\bm U$ is PH-simple.

Since $\bm U$ is nonsingular and $\bm v=-\bm U\one$, the vectors $\one,\bm U\one,\ldots,\bm U^{n-1}\one$ also form a basis. For every $k\ge0$ we have
\[
\bm P\bm U^k\one=\bm T^k\one .
\]
This fixes the action of $\bm P$ on a basis, proving uniqueness, and gives \eqref{image} since the vectors on the right span $\mathcal K$ by Cayley--Hamilton.
\end{proof}

\end{document}